\documentclass[11pt]{amsart}

\usepackage[T1]{fontenc}
\usepackage{lmodern}
\usepackage{amsmath,amssymb,mathtools}
\usepackage{xcolor}
\usepackage[hidelinks]{hyperref}
\hypersetup{
  pdftitle={Ill-Posedness for Sign-Changing Schrodinger Dispersion},
  pdfauthor={Felice Iandoli}
}

\allowdisplaybreaks

\newtheorem{theorem}{Theorem}[section]
\newtheorem{proposition}[theorem]{Proposition}
\newtheorem{lemma}[theorem]{Lemma}

\theoremstyle{remark}
\newtheorem{remark}[theorem]{Remark}
\newtheorem{definition}[theorem]{Definition}
\numberwithin{equation}{section}

\newcommand{\T}{\mathbb T}
\newcommand{\R}{\mathbb R}
\newcommand{\C}{\mathbb C}

\newcommand{\dd}{\,\mathrm d}

\newcommand{\supp}{\operatorname{supp}}
\newcommand{\sgn}{\operatorname{sgn}}

\newcommand{\weakstarto}{\overset{\ast}{\rightharpoonup}}

\title[Sign-changing Schr\"odinger dispersion]
{Ill-Posedness for Sign-Changing Schr\"odinger Dispersion}

\author[F. Iandoli]{Felice Iandoli}
\address{Dipartimento di Matematica e Informatica\\
Universit\`a della Calabria, 87036 Rende, Italy}
\email{felice.iandoli@unical.it}

\makeatletter
\@namedef{subjclassname@2020}{%
  \textup{2020} Mathematics Subject Classification}
\makeatother

\begin{document}

\begin{abstract}
We prove strong $H^m$ ill-posedness, $m>3$, for quasilinear Schr\"odinger
equations whose principal coefficient changes sign.  We
construct smooth data converging in $H^m$ for which either no strong solution
exists or every strong solution has arbitrarily large $H^m$ norm on intervals
shrinking to zero.
\end{abstract}

\maketitle

\section{Introduction and main result}

Let $\mathfrak a\in C^\infty(\T\times\C;\R)$, where derivatives in
the complex variable are understood in the real sense.  We study the Cauchy
problem
\begin{equation}
\left\{
\begin{aligned}
 i\partial_tu+\mathfrak a(x,u)\partial_x^2u&=0,
       &&(t,x)\in[0,T]\times\T,\\
 u(0,x)&=u_0(x),
\end{aligned}
\right.
\label{eq:main}
\end{equation}
where $\T=\R/(2\pi\mathbb Z)$ and $u$ is complex-valued.  For every
nonnegative integer $\ell$, we use
$\|v\|_{H^\ell}^2:=\sum_{j=0}^\ell
\|\partial_x^jv\|_{L^2}^2$.  Fix
$u_\star\in C^\infty(\T;\C)$, depending only on $x$, and set
\[
 a_\star(x):=\mathfrak a(x,u_\star(x)).
\]
We do not assume that $u_\star$ solves \eqref{eq:main}.  We write
$a_\star'$ for the total derivative
\begin{equation}
 a_\star'(x)
 =\partial_1\mathfrak a(x,u_\star(x))
  +D_z\mathfrak a(x,u_\star(x))[u_\star'(x)],
\label{eq:total-derivative}
\end{equation}
where $\partial_1\mathfrak a$ acts on the explicit $x$ variable and
$D_z\mathfrak a$ denotes the real differential in $z$.  Our
hypothesis is that $a_\star$ has a
simple zero, i.e. that there exists $x_{\star}\in\T$ such that
\begin{equation}
 a_\star(x_\star)=0,
 \qquad
  k:=a_\star'(x_\star)\neq0.
\label{eq:transverse}
\end{equation}
In particular, the principal coefficient changes sign at $x_\star$.
No global assumption on the zero set of $\mathfrak a$ is needed.

The motivating example is
\begin{equation}
 \mathfrak a(x,z)=1-|z|^2,
 \qquad
 i u_t+(1-|u|^2)u_{xx}=0.
\label{eq:optical-model}
\end{equation}
This nonlinear Schr\"odinger equation, with intensity-dependent
dispersion, has been considered in the optical literature; see
\cite{RossKevrekidisPelinovsky2021}.  Its coefficient is positive for
small amplitudes and changes sign across $|u|=1$.  In this case,
the condition \eqref{eq:transverse} becomes
\begin{equation}\label{eq:trans}
 |u_\star(x_\star)|=1,
 \qquad
 \partial_x|u_\star|^2(x_\star)\neq0.
\end{equation}
For instance, $u_\star(x)=1+\sin x$, satisfies
\eqref{eq:trans}.

The factor $1-|u|^2$ also occurs in the defocusing
Ablowitz--Ladik lattice
\[
 \partial_tq_n=i(1-|q_n|^2)(q_{n-1}+q_{n+1});
\]
see \cite{BessonovGubkin2025}.\footnote{The author thanks Luis Vega for
bringing this reference to his attention.}
Under the phase rotation
$u_n=e^{-2it}q_n$, the equation becomes
\[
 i\partial_tu_n+(1-|u_n|^2)\Delta_du_n-2|u_n|^2u_n=0,
 \qquad
 \Delta_du_n=u_{n-1}-2u_n+u_{n+1}.
\]
Thus, apart from the zeroth-order term, its principal spatial coupling
is a discrete analogue of \eqref{eq:optical-model}.  The analysis in
\cite{BessonovGubkin2025} concerns the regime $|q_n|<1$; the
obstruction considered here arises from a transverse crossing of the
level $|u|=1$ in the continuum.

The nondegenerate Cauchy theory for quasilinear Schr\"odinger equations
includes, among others,
\cite{DeBouardHayashiNaumkinSaut1999,Poppenberg2001,Colin2002,
LimPonce2002,KenigPonceVega2004,MarzuolaMetcalfeTataru2012,
IfrimTataru2025}.  On tori, local
well-posedness under ellipticity or structural assumptions was proved
on the circle by Feola and Iandoli \cite{FeolaIandoli2019}, in the
Hamiltonian setting on higher-dimensional tori in
\cite{FeolaIandoli2022}, and at sharper Sobolev regularity in
\cite{Iandoli2024}.  In particular, \cite{FeolaIandoli2019} gives
local existence for \eqref{eq:optical-model} for sufficiently small
even data.  Other degenerate models are treated in
\cite{HarropGriffithsMarzuola2022}.

Jeong and Oh \cite[Theorem~1.1]{JeongOh2026} prove norm inflation or
nonexistence for a class of quasilinear Schr\"odinger equations whose
second-order coefficient is the squared modulus of the unknown.  Their
construction perturbs a regular solution whose initial datum $f_0$
has a simple zero.  Taylor expansion gives
$|f_0(x)|^2=|f_0'(x_\star)|^2(x-x_\star)^2
+O(|x-x_\star|^3)$, so this coefficient has a quadratic zero and
remains nonnegative.  Condition \eqref{eq:transverse} instead gives a
simple, sign-changing zero, which is not covered by their theorem.
Moreover, $u_\star$ is only a fixed smooth function and is not assumed
to generate a solution on any time interval.

\begin{definition}\label{def:strong}
Let $m>3$ be an integer.  A \emph{strong $H^m$ solution} of
\eqref{eq:main} on $[0,T]$ is a function
$u\in C([0,T];H^m(\T))\cap C^1([0,T];H^{m-2}(\T))$
that satisfies \eqref{eq:main} in $C([0,T];H^{m-2}(\T))$.
\end{definition}
The main result is the following.
\begin{theorem}\label{thm:main}
Let $\mathfrak a\in C^\infty(\T\times\C;\R)$, let $m>3$ be an
integer, and let $u_\star\in C^\infty(\T;\C)$.  Assume that
\eqref{eq:transverse} holds at some $x_\star\in\T$.  Then there exist
$u_{0,n}\in C^\infty(\T;\C)$ and $t_n\rightarrow0$ such that
\begin{equation}
 u_{0,n}\longrightarrow u_\star
 \quad\text{in }H^m(\T),
\label{eq:data-conv}
\end{equation}
and, for every $n\geq1$, either no strong $H^m$ solution with initial
datum $u_{0,n}$ exists on $[0,t_n]$, or every such solution satisfies
\[
 \sup_{0\leq t\leq t_n}\|u(t)\|_{H^m}>n.
\]
\end{theorem}


We briefly describe the proof.
After translating $x_\star$ to zero, set
$a(t,x)=\mathfrak a(x,u(t,x))$ for a solution $u$.  The equation and
the chain rule give
$a_t=aD_z\mathfrak a(x,u)[iu_{xx}]$.  At each fixed $x$ this is a
scalar linear equation for $a(t,x)$, so a zero of $a$ persists for as
long as the strong solution exists.  We perturb $u_\star$ by
$\delta\varepsilon^{m-1/2}h(x/\varepsilon)$, with $h$ supported away
from the origin.  The exponent $m-1/2$ keeps its $H^m$ size of order
$\delta$ and, after setting $x=\varepsilon y$, gives the exact contribution
$\delta h^{(m)}(y)$ to $\varepsilon^{1/2}\partial_x^m u_0(\varepsilon y)$.
Since $h$ vanishes near zero, the value and slope of the initial coefficient
there remain $0$ and $k$.  If the
corresponding solutions were uniformly bounded in $H^m$ for
$0\leq t\leq2\varepsilon$, this identity and the estimates proved below
would give $a(t,0)=0$ and $a_x(t,0)=k+O(\varepsilon)$ throughout the
interval.

We now use $t=\varepsilon\tau$ and $x=\varepsilon y$.  Since $x$ has
period $2\pi$, the variable $y$ lives on
$\T_\varepsilon:=\R/(2\pi\varepsilon^{-1}\mathbb Z)$.  This is the
expanding torus: its period $2\pi/\varepsilon$ tends to infinity, so
every fixed bounded $y$-interval lies in a fundamental interval for
small $\varepsilon$.

After differentiating the equation $m$ times, set
$z_\varepsilon(\tau,y):=\varepsilon^{1/2}\partial_x^m
u(\varepsilon\tau,\varepsilon y)$ and
$A_\varepsilon(\tau,y):=\varepsilon^{-1}a(\varepsilon\tau,
\varepsilon y)$.
The factor $\varepsilon^{1/2}$ compensates for
$\dd x=\varepsilon\dd y$, so the $H^m$ bound gives a uniform $L^2$
bound for $z_\varepsilon$.  From $a(\varepsilon\tau,0)=0$, its slope
$k+O(\varepsilon)$, and the bounded second derivative, Taylor's formula
gives $A_\varepsilon\to ky$ and
$\partial_yA_\varepsilon\to k$ locally uniformly, so the sign change
remains visible in the limiting coefficient $ky$.  Writing the other
Leibniz terms as $R_\varepsilon$, we obtain
\begin{equation}\label{eq:max_der}
 i\partial_\tau z_\varepsilon
 +A_\varepsilon\partial_y^2z_\varepsilon
 +m(\partial_yA_\varepsilon)\partial_yz_\varepsilon
 =R_\varepsilon,
 \qquad R_\varepsilon\longrightarrow0
 \quad\text{in distributions}.
\end{equation}

At $\tau=0$,
$z_\varepsilon(0,y)=\varepsilon^{1/2}u_\star^{(m)}(\varepsilon y)
+\delta h^{(m)}(y)$.  On the growing intervals the first term converges
weakly to zero, while the second is fixed.  Hence weak compactness and
\eqref{eq:max_der} give an $L^2$ solution of
\begin{equation}\label{eq:limiting}i z_\tau+k(yz_{yy}+mz_y)=0
\end{equation}
with initial datum $\delta h^{(m)}$,
whose Fourier transform does not vanish at $-1/k$.


After spatial Fourier transformation, the limiting equation
becomes a transport equation with vector field $-k\xi^2\partial_\xi$.
The characteristic starting from the finite frequency $-1/k$ reaches
infinity at time one.  On the region whose backward characteristics
reach the initial time, the exact formula forces a polynomial non-$L^2$
tail whenever the initial Fourier transform is nonzero at $-1/k$.
Hence the candidate solution cannot belong to $L^2$ at time one,
contradicting the bound inherited from the nonlinear solutions.
\begin{remark}
The ill-posedness mechanism involves both the degenerate principal part and the
subprincipal term. Consider \eqref{eq:limiting}, since
$k(yz_{yy}+mz_y)=k\partial_y(yz_y)+k(m-1)z_y$, 
we rewrite the model as follows
\[
 i\partial_\tau z+\partial_y(ky\partial_yz)
 +k(m-1)\partial_yz=0,
\]
with $a(y)=ky$ and $b(y)=k(m-1)$.  For $y,y_0\in\mathbb R\setminus\{0\}$ with $yy_0>0$,
\[
 \int_{y_0}^{y}\frac{\operatorname{Re}b(s)}{2a(s)}\dd s
 =\frac{m-1}{2}\log\left|\frac{y}{y_0}\right|.
\]
In the notation of Jeong and Oh \cite[(1-19)]{JeongOh2026}, the
classical Takeuchi--Mizohata condition
\cite{Takeuchi1980,Mizohata1981} requires these integrals to be
uniformly bounded; the latter expression instead diverges as
$y\to0$.
Thus the mechanism of our ill-posedness result is somehow generated by the failure of the  Takeuchi--Mizohata condition.

\end{remark}


\section{The Fourier obstruction}

The following lemma makes the preceding Fourier argument rigorous at
the weak $L^2$ regularity.


\begin{lemma}\label{lem:fourier}
Let $ k\in\R\setminus\{0\}$, let $m\geq2$ be an integer, and let
$z_0\in\mathcal S(\R)$.  If
\begin{equation}
 \widehat z_0\left(-\frac1 k\right)\neq0,
\label{eq:nonzero-frequency}
\end{equation}
then there is no
$
 z\in C_{\mathrm w}([0,1];L^2(\R))
$
which solves
\begin{equation}
\left\{
\begin{aligned}
 i\partial_\tau z+ k
 \bigl(y\partial_y^2z+m\partial_yz\bigr)&=0,\\
 z(0)&=z_0
\end{aligned}
\right.
\label{eq:model}
\end{equation}
in $\mathcal D'((0,1)\times\R)$, where $z(0)=z_0$ denotes the weak
$L^2$ trace at $\tau=0$.
\end{lemma}

\begin{proof}
Suppose that such a solution exists.  Set
$g(\tau,\xi)=\widehat z(\tau,\xi)$ and $g_0=\widehat z_0$, with the
Fourier convention
$\widehat f(\xi)=\int_\R e^{-iy\xi}f(y)\dd y$.  By Plancherel's
theorem, $g\in C_{\mathrm w}([0,1];L^2(\R))$ and $g(0)=g_0$.  The
uniform boundedness principle gives
$\sup_{0\leq\tau\leq1}\|g(\tau)\|_{L^2}<\infty$.  All terms in
\eqref{eq:model} are tempered in $y$, so we may take the spatial
Fourier transform.  The identities
\[
 \widehat{y z_{yy}}
 =i\partial_\xi(-\xi^2g)
 =-i(2\xi g+\xi^2g_\xi),
 \qquad
 \widehat{z_y}=i\xi g,
\]
hold in the sense of tempered distributions.  They transform
\eqref{eq:model} on $(0,1)\times\R$ into
\begin{equation}
 \partial_\tau g- k\xi^2\partial_\xi g
 + k(m-2)\xi g=0.
\label{eq:fourier-transport}
\end{equation}
Set $b(\xi)=- k\xi^2$ and
$c(\xi)= k(m-2)\xi$.  The characteristic starting at the frequency
$\eta$ solves $\partial_\tau X=b(X)$ with
$X(0,\eta)=\eta$, and hence
\begin{equation}
 X(\tau,\eta)=\frac{\eta}{1+ k\tau\eta}.
\label{eq:char}
\end{equation}
For fixed $\tau\geq0$, set
$I_\tau:=\{\eta\in\R:1+ k\tau\eta>0\}$ and
$J_\tau:=\{\xi\in\R:1- k\tau\xi>0\}$.  The map
$\eta\mapsto X(\tau,\eta)$ is a smooth diffeomorphism from $I_\tau$
onto $J_\tau$, since
$\partial_\eta X(\tau,\eta)=(1+ k\tau\eta)^{-2}>0$.  Its inverse and
its derivative are
$Y(\tau,\xi)=\xi/(1- k\tau\xi)$ and
$\partial_\xi Y(\tau,\xi)=(1- k\tau\xi)^{-2}$, respectively.
The set of points whose backward characteristic reaches the initial
slice at a finite frequency is
\begin{equation}
 \mathcal D
 :=\{(\tau,\xi)\in(0,1)\times\R:
                 1- k\tau\xi>0\}.
\label{eq:causal-domain}
\end{equation}
Indeed, for $(\tau,\xi)\in\mathcal D$ the backward characteristic is
$X(s;\tau,\xi)=\xi/[1- k(\tau-s)\xi]$ for
$0\leq s\leq\tau$.
Its denominator is affine in $s$ and positive at both endpoints,
hence positive throughout the interval; the characteristic reaches
$\tau=0$ at the frequency $Y(\tau,\xi)$.  If $1-k\tau\xi\leq0$, it
instead escapes to infinity before reaching the initial slice, or
precisely at $\tau=0$ in the case of equality.

We first treat the case $g\in C^1([0,1]\times\R)$.  The chain rule and
\eqref{eq:fourier-transport} give
\[
 \frac{\dd}{\dd\tau}g(\tau,X(\tau,\eta))
 =-c(X(\tau,\eta))g(\tau,X(\tau,\eta)).
\]
Since
$c(X)= k(m-2)\eta/(1+ k\tau\eta)
=\partial_\tau\log(1+ k\tau\eta)^{m-2}$, it follows that
$(1+ k\tau\eta)^{m-2}g(\tau,X(\tau,\eta))$ is constant along every
characteristic remaining finite on $[0,\tau]$ and equals $g_0(\eta)$
at $\tau=0$.  Inverting the characteristic map gives
\begin{equation}
 g(\tau,\xi)
 =
 (1- k\tau\xi)^{m-2}
 g_0\left(\frac{\xi}{1- k\tau\xi}\right),
 \qquad \xi\in J_\tau,\quad 0\leq\tau\leq1.
\label{eq:forced-formula}
\end{equation}
In particular,
\begin{equation}
 g(1,\xi)
 =
 (1- k\xi)^{m-2}
 g_0\left(\frac{\xi}{1- k\xi}\right),
 \qquad \xi\in J_1.
\label{eq:terminal-formula}
\end{equation}
Let $\sigma=\sgn( k)$ and write $\xi=-\sigma r$, $r>0$.
This ray lies in $J_1$, since $1- k\xi=1+| k|r>0$.
Moreover,
\[
 \left|\frac{-\sigma r}{1+| k|r}+\frac1 k\right|
 =\frac1{| k|(1+| k|r)}\longrightarrow0
 \qquad\text{as }r\to+\infty.
\]
The function $g_0$ is continuous and does not vanish at
$-1/ k$.  Hence there exist $c_0>0$ and $R>0$ such that
$|g_0(-\sigma r/(1+| k|r))|\geq c_0$ for $r\geq R$.
Thus \eqref{eq:terminal-formula} yields
\begin{equation}
 |g(1,-\sigma r)|
 \geq c_0(1+| k|r)^{m-2},
 \qquad r\geq R.
\label{eq:polynomial-tail}
\end{equation}
Since $m\geq2$, the integral
$\int_R^\infty(1+| k|r)^{2(m-2)}\dd r$ diverges.  This contradicts
$g(1)\in L^2(\R)$ and completes the classical case.

We turn to distributional solutions.  Fix $0<T<1$ and a bounded
interval $I\subset\subset I_T$.  Then
$1+ k\tau\eta$ is bounded away from zero on
$[0,T]\times\overline I$, and
$\Phi(\tau,\eta):=(\tau,X(\tau,\eta))$ is a smooth diffeomorphism on
a neighborhood of this cylinder.  Set
$\widetilde g(\tau,\eta):=g(\tau,X(\tau,\eta))$ and
$P(\tau,\eta):=(1+ k\tau\eta)^{m-2}$.  Both functions are locally
integrable there.  Let
$\psi\in C_c^\infty((0,T)\times I)$ and write
$J=\partial_\eta X$.  Define
\[
 \begin{aligned}
 \varphi(\tau,X(\tau,\eta))
 &:=\frac{\psi(\tau,\eta)}{J(\tau,\eta)},
 &\qquad &(\tau,\eta)\in(0,T)\times I,\\
 \varphi(\tau,\xi)&:=0,
 &&(\tau,\xi)\in
 ((0,1)\times\R)\setminus\Phi((0,T)\times I).
 \end{aligned}
\]
Since $\supp\psi\subset\subset(0,T)\times I$, we have
$\varphi\in C_c^\infty((0,1)\times\R)$.  The weak form of
\eqref{eq:fourier-transport} is
\begin{equation}
 \iint g\bigl[-\varphi_\tau
 -\partial_\xi(b\varphi)+c\varphi\bigr]
 \,\dd\xi\dd\tau=0.
\label{eq:transport-weak}
\end{equation}
The identities $X_\tau=b(X)$ and $J_\tau=b'(X)J$ give
\[
 \bigl[-\varphi_\tau-\partial_\xi(b\varphi)
       +c\varphi\bigr](\tau,X)J
 =-\partial_\tau(J\varphi(\tau,X))
  +c(X)J\varphi(\tau,X).
\]
Using $\xi=X(\tau,\eta)$ and $\dd\xi=J\dd\eta$ in
\eqref{eq:transport-weak} gives
\[
 \iint\widetilde g(\tau,\eta)
 \bigl[-\psi_\tau+c(X(\tau,\eta))\psi\bigr]
 \,\dd\eta\dd\tau=0.
\]
Hence $\partial_\tau\widetilde g+c(X)\widetilde g=0$ in distributions.
Since
$P_\tau/P= k(m-2)\eta/(1+ k\tau\eta)=c(X(\tau,\eta))$,
the distribution $Q:=P\widetilde g$ is independent of $\tau$:
$\partial_\tau Q=0$ on $(0,T)\times I$.

To identify $Q$, let $\chi\in C_c^\infty(I)$, extended by zero
outside $I$.  Testing $\partial_\tau Q=0$ against
$\rho(\tau)\chi(\eta)$, $\rho\in C_c^\infty(0,T)$, shows that
$\tau\mapsto\langle Q(\tau),\chi\rangle$ is constant almost
everywhere.  For fixed $\tau$ this is a spatial pairing, and changing
variables from $\eta$ to $\xi=X(\tau,\eta)$ gives
\begin{equation}
 \langle Q(\tau),\chi\rangle
 =\int_{J_\tau} g(\tau,\xi)
 (1- k\tau\xi)^{-m}
 \chi\left(\frac{\xi}{1- k\tau\xi}\right)\dd\xi.
\label{eq:trace-pairing}
\end{equation}
The exponent $-m$ consists of the exponent $-(m-2)$ contributed by
$P$ after inversion and the exponent $-2$ from the Jacobian
$\dd\eta=(1- k\tau\xi)^{-2}\dd\xi$.  After extension by zero outside
$J_\tau$, the multiplier of $g(\tau,\xi)$ in
\eqref{eq:trace-pairing} is supported in the compact set
$X(\tau,\supp\chi)\subset\subset J_\tau$ and
converges to $\chi$ in $C_c^\infty(\R)$, hence in $L^2(\R)$, as
$\tau\rightarrow0$.  Weak continuity and the uniform $L^2$ bound
therefore give
$\langle Q(\tau),\chi\rangle\to\langle g_0,\chi\rangle$.
Since $Q$ is independent of $\tau$, this limit identifies it with
$g_0$ in $\mathcal D'((0,T)\times I)$.  Formula
\eqref{eq:trace-pairing} also shows that
$\tau\mapsto Q(\tau)$ is continuous in $\mathcal D'(I)$, so the
identity holds on every time slice.

For fixed $0\leq\tau_0<1$ and $I'\subset\subset I_{\tau_0}$, choose
$T\in(\tau_0,1)$ close enough that $I'\subset\subset I_T$, and then
$I'\subset\subset I\subset\subset I_T$.  Inverting the preceding identity gives
\eqref{eq:forced-formula} at $\tau_0$ on $X(\tau_0,I')$.  Since
$I'\subset\subset I_{\tau_0}$ was arbitrary, the formula holds almost
everywhere on $J_{\tau_0}$.

It remains to recover final the  time.  Let $U$ be a bounded open
interval with
$\overline U\subset\subset J_1$, and set
\[
 F_\tau(\xi):=(1- k\tau\xi)^{m-2}
 g_0\left(\frac{\xi}{1- k\tau\xi}\right).
\]
For $\tau<1$ sufficiently close to $1$, one has
$\overline U\subset\subset J_\tau$, and \eqref{eq:forced-formula} gives
$g(\tau)=F_\tau$ almost everywhere on $U$.  Since
$1- k\tau\xi$ stays uniformly bounded away from zero on $U$, the
smoothness of $g_0$ implies $F_\tau\to F_1$ in $L^2(U)$ as
$\tau\rightarrow1$.  For every $\varphi\in C_c^\infty(U)$, weak
$L^2$ continuity gives the first equality below, the identity
$g(\tau)=F_\tau$ on $U$ gives the second, and the strong convergence
$F_\tau\to F_1$ gives the third:
\[
 \langle g(1),\varphi\rangle
 =\lim_{\tau\rightarrow1}\langle g(\tau),\varphi\rangle
 =\lim_{\tau\rightarrow1}\langle F_\tau,\varphi\rangle
 =\langle F_1,\varphi\rangle.
\]
Thus $g(1)=F_1$ in $\mathcal D'(U)$, hence almost everywhere on $U$.
Since $U\subset\subset J_1$ was arbitrary, \eqref{eq:terminal-formula} holds
almost everywhere on $J_1$.  Consequently,
\eqref{eq:polynomial-tail} holds for almost every $r\geq R$, which
contradicts $g(1)\in L^2(\R)$.
\end{proof}


\section{The nonlinear compactness argument}

We perform the translation $x\mapsto x+x_\star$ and we keep the notation
$\mathfrak a$ and $u_\star$ for the translated coefficient  and
function.  Thus $x_\star=0$ throughout this section, and we set
\begin{equation}
 a_\star(x)=\mathfrak a(x,u_\star(x)),
 \qquad
 a_\star(0)=0,
 \qquad
 a_\star'(0)= k\neq0.
\label{eq:kappa}
\end{equation}

Fix an integer $m>3$ and choose
$0\leq\psi\in C_c^\infty((1,2))$, $\psi\not\equiv0$.  Set
\begin{equation}
 h(y)=e^{-iy/ k}\psi(y),
 \qquad
 \widehat h\left(-\frac1 k\right)
 =\int_\R\psi(y)\dd y\neq0.
\label{eq:h-choice}
\end{equation}
For $\delta>0$ and $0<\varepsilon<1$, let
\begin{equation}
 u_0^{\delta,\varepsilon}(x)
 =
 u_\star(x)
 +\delta\varepsilon^{m-\frac12}
 h\left(\frac{x}{\varepsilon}\right).
\label{eq:concentrated-data}
\end{equation}
The second term is defined in the coordinate interval
$(-\pi,\pi)$ and extended periodically.  Since
$\supp h\subset(1,2)$ and $0<\varepsilon<1$, its support is contained
in $(\varepsilon,2\varepsilon)\subset(0,2)\subset(-\pi,\pi)$;
hence its periodic extension is smooth.  Moreover,
$h(x/\varepsilon)=0$ whenever
$|x|<\varepsilon$, so on that whole neighborhood one has
\begin{equation}
 u_0^{\delta,\varepsilon}(x)=u_\star(x),
 \qquad
 \mathfrak a(x,u_0^{\delta,\varepsilon}(x))=a_\star(x).
\label{eq:local-profile-agreement}
\end{equation}
 Evaluating \eqref{eq:local-profile-agreement} at
zero and then taking its total derivative in $x$ gives
\begin{equation}
\begin{aligned}
 \mathfrak a(0,u_0^{\delta,\varepsilon}(0))
 &=a_\star(0)=0,\\
 \left.\frac{\dd}{\dd x}
 \mathfrak a(x,u_0^{\delta,\varepsilon}(x))\right|_{x=0}
 &=\partial_1\mathfrak a(0,u_\star(0))
   +D_z\mathfrak a(0,u_\star(0))[u_\star'(0)]
   =a_\star'(0)= k.
\end{aligned}
\label{eq:same-zero}
\end{equation}
The last equality comes from \eqref{eq:kappa}.

For $0\leq j\leq m$,
\[
 \partial_x^j
 \left[
  \delta\varepsilon^{m-\frac12}
  h\left(\frac{x}{\varepsilon}\right)
 \right]
 =\delta\varepsilon^{m-j-\frac12}
  h^{(j)}\left(\frac{x}{\varepsilon}\right).
\]
Its support is contained in
$(\varepsilon,2\varepsilon)\subset(-\pi,\pi)$, so the periodic
$L^2$ norm may be computed in this coordinate interval.  The change
of variables $x=\varepsilon y$, with $\dd x=\varepsilon\dd y$, gives
\begin{equation}
 \left\|
  \partial_x^j
  \left[
  \delta\varepsilon^{m-\frac12}
   h\left(\frac{x}{\varepsilon}\right)
  \right]\right\|_{L^2(\T)}
 =\delta\varepsilon^{m-j}\|h^{(j)}\|_{L^2(\R)}.
\label{eq:scaling-data}
\end{equation}
The highest order
derivative, corresponding to $j=m$, has an $L^2$ norm independent of
$\varepsilon$, whereas every lower derivative tends to zero.
Thus, for $0<\varepsilon\leq1$,
\begin{equation}
 \|u_0^{\delta,\varepsilon}-u_\star\|_{H^m}
 \leq C_h\delta,
\label{eq:uniform-data-distance}
\end{equation}
where $C_h^2=\sum_{j=0}^m\|h^{(j)}\|_{L^2(\R)}^2$.  In particular,
\begin{equation}
 \|u_0^{\delta,\varepsilon}-u_\star\|_{H^m}
 \longrightarrow
 \delta\|h^{(m)}\|_{L^2}
 \quad\text{as }\varepsilon\rightarrow0.
\label{eq:data-distance}
\end{equation}

The following proposition is the main nonlinear argument.

\begin{proposition}\label{prop:no-bounded-family}
Fix $\delta>0$ and $0<M<\infty$.  There exists
$0<\varepsilon_0\leq1$, depending on
$\mathfrak a,\delta,M,u_\star$, and $m$, such
that, for
every $0<\varepsilon<\varepsilon_0$, no strong $H^m$ solution of
\eqref{eq:main} with initial datum
$u_0^{\delta,\varepsilon}$ on $[0,2\varepsilon]$ can satisfy
\begin{equation}
 \sup_{0\leq t\leq2\varepsilon}
 \|u(t)\|_{H^m}\leq M.
\label{eq:uniform-Hm}
\end{equation}
\end{proposition}
The proof is by contradiction and is based on two preliminary lemmas.
The first shows that the zero of the principal coefficient remains at
the same spatial point and that its slope stays close to $k$ on the
time scale $t=O(\varepsilon)$.  The second derives the rescaled
equation on an expanding torus and provides the estimates needed for
compactness.  Proposition~\ref{prop:no-bounded-family} then follows
by passing to the limit and applying Lemma~\ref{lem:fourier}.

\begin{lemma}
\label{lem:coefficient-persistence}
Fix $\delta>0$ and $0<M<\infty$.  Let
$(\varepsilon_\nu)_{\nu\geq1}\subset(0,1)$ satisfy
$\varepsilon_\nu\rightarrow0$ as $\nu\rightarrow\infty$.  For each $\nu\geq1$, let $u_\nu$ be
a strong $H^m$ solution of \eqref{eq:main} on
$[0,2\varepsilon_\nu]$ with initial datum
$u_0^{\delta,\varepsilon_\nu}$ and assume that
\begin{equation}
 \sup_\nu\sup_{0\leq t\leq2\varepsilon_\nu}
 \|u_\nu(t)\|_{H^m}\leq M.
\label{eq:contr-bound}
\end{equation}
Set $a_\nu(t,x)=\mathfrak a(x,u_\nu(t,x))$.  Then there is a
real-valued function $q_\nu$ such that
$\partial_ta_\nu=a_\nu q_\nu$.  There is a constant $C$, depending
only on $\mathfrak a,\delta,M,u_\star$, and $m$, but not on $\nu$,
such that
\[
 \sup_\nu\sup_{0\leq t\leq2\varepsilon_\nu}
 \bigl(\|q_\nu(t)\|_{H^{m-2}}
       +\|a_\nu(t)\|_{H^m}\bigr)\leq C.
\]
Moreover, the zero at $x=0$ persists and, uniformly for
$0\leq t\leq2\varepsilon_\nu$,
\[
 a_\nu(t,0)=0,
 \qquad
 |\partial_xa_\nu(t,0)- k|\leq C\varepsilon_\nu,
 \qquad
 \|\partial_x^2a_\nu(t)\|_{L^\infty}\leq C.
\]
\end{lemma}

\begin{proof}
Write $u_\nu=r_\nu+i s_\nu$ and set
$\alpha(x,r,s):=\mathfrak a(x,r+i s)\in\R$.
If $z=r+i s$ and $v=v_1+i v_2$, then $D_z\mathfrak
a(x,z)[v]$ denotes the differential of the real-valued map
$(r,s)\mapsto\alpha(x,r,s)$ applied to $(v_1,v_2)$:
$
 D_z\mathfrak a(x,r+i s)[v]
 =\alpha_r(x,r,s)v_1+\alpha_s(x,r,s)v_2\in\R$.
The coefficient along the solution is
$
 a_\nu(t,x)
 =\mathfrak a(x,u_\nu(t,x))
 =\alpha(x,r_\nu(t,x),s_\nu(t,x))$.
For fixed $t$, every $\partial_x^ja_\nu$ below denotes the total
spatial derivative of this composite function.  The chain
rule  gives
\begin{equation}
\begin{aligned}
 \partial_xa_\nu
 &=\alpha_x(x,r_\nu,s_\nu)
   +\alpha_r(x,r_\nu,s_\nu)\partial_xr_\nu
   +\alpha_s(x,r_\nu,s_\nu)\partial_xs_\nu\\
 &=\partial_1\mathfrak a(x,u_\nu)
   +D_z\mathfrak a(x,u_\nu)[\partial_xu_\nu].
\end{aligned}
\label{eq:composed-spatial-derivative}
\end{equation}

Equation \eqref{eq:main} gives
$u_{\nu,t}=ia_\nu u_{\nu,xx}$.  Taking real and imaginary parts gives
$
 \partial_tr_\nu=-a_\nu\partial_x^2s_\nu,
 \qquad
 \partial_ts_\nu=a_\nu\partial_x^2r_\nu$.
Define
\begin{equation*}
\begin{aligned}
 q_\nu
 &:=D_z\mathfrak a(x,u_\nu)[i u_{\nu,xx}]\\
 &=-\alpha_r(x,r_\nu,s_\nu)\partial_x^2s_\nu
   +\alpha_s(x,r_\nu,s_\nu)\partial_x^2r_\nu.
\end{aligned}
\end{equation*}
In particular, $q_\nu$ is real-valued.    Since
$\mathfrak a$ has no explicit time dependence, the  chain rule gives
\begin{equation}
\begin{aligned}
 \partial_ta_\nu
 &=\alpha_r(x,r_\nu,s_\nu)\partial_tr_\nu
   +\alpha_s(x,r_\nu,s_\nu)\partial_ts_\nu\\
 &=a_\nu\bigl(
   -\alpha_r(x,r_\nu,s_\nu)\partial_x^2s_\nu
   +\alpha_s(x,r_\nu,s_\nu)\partial_x^2r_\nu
   \bigr)=a_\nu q_\nu.
\end{aligned}
\label{eq:a-evolution}
\end{equation}
By \eqref{eq:contr-bound}, the Sobolev product estimate, and the
Moser composition estimate,
\begin{equation}
 \sup_{\nu,t}
 \bigl(\|q_\nu(t)\|_{H^{m-2}}
       +\|a_\nu(t)\|_{H^m}\bigr)
 \leq C_{\mathfrak a,M}.
\label{eq:coefficient-bounds}
\end{equation}
Since $m>3$ is an integer, $m-2\geq2$, and the one-dimensional
Sobolev embedding gives
$
 H^{m-2}(\T)\hookrightarrow H^2(\T)\hookrightarrow C^1(\T).
$
In particular, $q_\nu$ is uniformly bounded in $C^1(\T)$.
The identity \eqref{eq:a-evolution} holds in
$C([0,2\varepsilon_\nu];H^{m-2}(\T))$ and hence pointwise in $x$.
For each fixed $x$ it is a scalar ODE in $t$, whose solution is
\begin{equation}
 a_\nu(t,x)
 =
 a_\nu(0,x)
 \exp\left(\int_0^tq_\nu(s,x)\dd s\right).
\label{eq:a-formula}
\end{equation}
Since $a_\nu(0,0)=0$ by \eqref{eq:same-zero}, uniqueness for this ODE
yields
\begin{equation}
 a_\nu(t,0)=0.
\label{eq:zero-persist}
\end{equation}
Set
$Q_\nu(t,x):=\exp\bigl(\int_0^tq_\nu(s,x)\dd s\bigr)$.
Since
$q_\nu\in C([0,2\varepsilon_\nu];C^1(\T))$, the function
$Q_\nu(t,\cdot)$ belongs to $C^1(\T)$ and
\[
 \partial_xQ_\nu(t,x)
 =Q_\nu(t,x)
  \int_0^t\partial_xq_\nu(s,x)\dd s.
\]
Differentiating \eqref{eq:a-formula} in $x$ and using
\eqref{eq:same-zero}, we obtain
\[
 \partial_xa_\nu(t,0)
 =\partial_xa_\nu(0,0)Q_\nu(t,0)
   +a_\nu(0,0)\partial_xQ_\nu(t,0)
 = k Q_\nu(t,0).
\]
Here the reality of $q_\nu$ gives $Q_\nu(t,0)>0$, so the slope has
the sign of $k$.  Using the uniform bound for $q_\nu$,
$t\leq2\varepsilon_\nu$, $\varepsilon_\nu<1$, and
$e^r-1\leq re^r$ for $r\geq0$, we obtain
\[
 |Q_\nu(t,0)-1|
 \leq
 \exp\left(\int_0^t|q_\nu(s,0)|\dd s\right)-1
 \leq e^{2C_{\mathfrak a,M}\varepsilon_\nu}-1
 \leq C_M\varepsilon_\nu.
\]
Therefore
\begin{equation}
 \partial_xa_\nu(t,0)
 =
  k
 \exp\left(\int_0^tq_\nu(s,0)\dd s\right)
 =
  k+O_M(\varepsilon_\nu)
\label{eq:slope-persist}
\end{equation}
for $0\leq t\leq2\varepsilon_\nu$.  Here and below the notation
$O_M(\cdot)$ may also depend on $\mathfrak a,u_\star,m$, and
$\delta$.  Furthermore, \eqref{eq:coefficient-bounds} and $m>3$
give
\[
 \|\partial_x^2a_\nu(t)\|_{L^\infty}
 \lesssim
 \|\partial_x^2a_\nu(t)\|_{H^{m-2}}
 \lesssim
 \|a_\nu(t)\|_{H^m}.
\]
Consequently,
$\sup_\nu\sup_t\|\partial_x^2a_\nu(t)\|_{L^\infty}
\leq C_{\mathfrak a,M}$, which proves the last bound in the statement.
\end{proof}

For the next lemma, fix $\delta>0$, $0<M<\infty$, and a family
$(\varepsilon_\nu,u_\nu)$ satisfying the hypotheses of
Lemma~\ref{lem:coefficient-persistence}, and recall the notation
$a_\nu(t,x)=\mathfrak a(x,u_\nu(t,x))$.  Set
\[
\begin{gathered}
 \T_\nu:=\R/(2\pi\varepsilon_\nu^{-1}\mathbb Z),
 \qquad
 I_\nu:=(-\pi/\varepsilon_\nu,\pi/\varepsilon_\nu),\\
 \Phi_\nu([y]_{2\pi/\varepsilon_\nu})
   :=[\varepsilon_\nu y]_{2\pi}.
\end{gathered}
\]
The map $\Phi_\nu$ identifies $\T_\nu$ with $\T$, so
$x=\varepsilon_\nu y$ is a valid change of coordinates.  Since
$\varepsilon_\nu\to0$, every fixed compact subset of $\R$ lies in
$I_\nu$ for all sufficiently large $\nu$.  This expanding-torus
construction is inspired by B\'ethuel, Gravejat, and Saut
\cite[Section~5]{BethuelGravejatSaut2009}.
For
$0\leq\tau\leq2$ and $y\in\T_\nu$, define
\begin{align}
 A_\nu(\tau,y)
 &:={}
 \frac{a_\nu(\varepsilon_\nu\tau,\varepsilon_\nu y)}
      {\varepsilon_\nu},
\label{eq:A}\\
 z_\nu(\tau,y)
 &:={}
 \varepsilon_\nu^{1/2}
 \partial_x^mu_\nu
 (\varepsilon_\nu\tau,\varepsilon_\nu y),
\label{eq:z}\\
 R_\nu(\tau,y)
&:={}
 -\varepsilon_\nu^{3/2}
 \sum_{j=2}^m\binom mj
 (\partial_x^ja_\nu)
 (\partial_x^{m-j+2}u_\nu).
\label{eq:R}
\end{align}
Periodic arguments $\varepsilon_\nu y$ are understood modulo $2\pi$,
and the factors in \eqref{eq:R} are evaluated at
$(\varepsilon_\nu\tau,\varepsilon_\nu y)$.  We view the rescaled
functions on $I_\nu$ whenever an integral norm is used.

\begin{lemma}
\label{lem:rescaled-equation}
According to the preceding notation, for every compact $K\subset\subset\R$ one has
\begin{equation}
 A_\nu\longrightarrow ky,\qquad
 \partial_yA_\nu\longrightarrow k,\qquad
 \partial_y^2A_\nu\longrightarrow0
\quad\text{in }L^\infty([0,2]\times K).
\label{eq:A-convergence}
\end{equation}
\begin{align}
 \sup_{0\leq\tau\leq2}
 \|z_\nu(\tau)\|_{L^2(I_\nu)}
 &\leq M,
\label{eq:z-L2}\\
 i\partial_\tau z_\nu
 +A_\nu\partial_y^2z_\nu
 +m(\partial_yA_\nu)\partial_yz_\nu
 &=R_\nu
 \quad\text{in }\mathcal D'((0,2)\times\T_\nu),
\label{eq:z-equation}\\
 \sup_{0\leq\tau\leq2}
 \|R_\nu(\tau)\|_{L^1(I_\nu)}
 &\leq C_{\mathfrak a,M}\varepsilon_\nu^{1/2}.
\label{eq:R-bound}
\end{align}
\end{lemma}

\begin{proof}
Fix a compact $K\subset\subset\R$ and take $\nu$ so large that
$[0,\varepsilon_\nu y]\subset(-\pi,\pi)$ for every $y\in K$.
Set $t_\nu=\varepsilon_\nu\tau$.  Since
$a_\nu(t_\nu,0)=0$, the integral form of Taylor's formula gives
\begin{equation}
\begin{aligned}
 A_\nu(\tau,y)
 &=\frac{a_\nu(t_\nu,\varepsilon_\nu y)
          -a_\nu(t_\nu,0)}{\varepsilon_\nu}\\
 &=y\int_0^1
   \partial_xa_\nu(t_\nu,\theta\varepsilon_\nu y)\dd\theta.
\end{aligned}
\label{eq:A-taylor}
\end{equation}
Subtracting $ k y$, adding and subtracting
$y\partial_xa_\nu(t_\nu,0)$, and applying Taylor's formula once more
to $\partial_xa_\nu$ yields
\begin{equation}
\begin{aligned}
 |A_\nu(\tau,y)- k y|
 &\leq |y|\,
    |\partial_xa_\nu(t_\nu,0)- k|\\
 &\quad+
  |y|\int_0^1
  |\partial_xa_\nu(t_\nu,\theta\varepsilon_\nu y)
    -\partial_xa_\nu(t_\nu,0)|\dd\theta\\
 &\leq C\varepsilon_\nu|y|
   +\frac12\varepsilon_\nu |y|^2
       \|\partial_x^2a_\nu(t_\nu)\|_{L^\infty}.
\end{aligned}
\label{eq:A-taylor-estimate}
\end{equation}
The right-hand side tends to zero uniformly on $[0,2]\times K$.

Differentiating \eqref{eq:A} with respect to the rescaled variable
gives the exact identity
\[
 \partial_yA_\nu(\tau,y)
 =\partial_xa_\nu(t_\nu,\varepsilon_\nu y).
\]
Taylor's formula for $\partial_xa_\nu$ therefore gives
\begin{equation}
\begin{aligned}
 |\partial_yA_\nu(\tau,y)- k|
 &\leq |\partial_xa_\nu(t_\nu,0)- k|\\
 &\quad+
 \left|\int_0^{\varepsilon_\nu y}
       \partial_x^2a_\nu(t_\nu,s)\dd s\right|\\
 &\leq C\varepsilon_\nu
   +\varepsilon_\nu|y|
      \|\partial_x^2a_\nu(t_\nu)\|_{L^\infty}.
\end{aligned}
\label{eq:Ay-taylor-estimate}
\end{equation}
This estimate also tends to zero uniformly on $[0,2]\times K$.
Differentiating \eqref{eq:A} twice gives
\begin{equation}
 \partial_y^2A_\nu(\tau,y)
 =\varepsilon_\nu
  \partial_x^2a_\nu(t_\nu,\varepsilon_\nu y),
\label{eq:Ayy-identity}
\end{equation}
and hence
\[
 \|\partial_y^2A_\nu\|_{L^\infty([0,2]\times K)}
 \leq
 \varepsilon_\nu
 \sup_{0\leq t\leq2\varepsilon_\nu}
 \|\partial_x^2a_\nu(t)\|_{L^\infty}.
\]
Combining \eqref{eq:slope-persist} with the last bound in
Lemma~\ref{lem:coefficient-persistence}, we obtain
\[
\begin{aligned}
 &\|A_\nu- k y\|_{L^\infty([0,2]\times K)}
 +\|\partial_yA_\nu- k\|_{L^\infty([0,2]\times K)}\\
 &\qquad
 +\|\partial_y^2A_\nu\|_{L^\infty([0,2]\times K)}
 \leq C_{K,\mathfrak a,M}\varepsilon_\nu.
\end{aligned}
\]
This proves \eqref{eq:A-convergence}.

The change of variables $x=\varepsilon_\nu y$, with
$\dd x=\varepsilon_\nu\dd y$, also gives
\[
 \|z_\nu(\tau)\|_{L^2(I_\nu)}^2
 =\int_{I_\nu}\varepsilon_\nu
   |\partial_x^mu_\nu(t_\nu,\varepsilon_\nu y)|^2\dd y
 =\int_{-\pi}^{\pi}
   |\partial_x^mu_\nu(t_\nu,x)|^2\dd x
 \leq M^2.
\]
The last inequality follows from the hypothesis
\eqref{eq:contr-bound}; hence this is \eqref{eq:z-L2}.

Let $a(t,x)=\mathfrak a(x,u(t,x))$, with $\partial_x^ja$ denoting the
total spatial derivatives of this composition.  Applying
$\partial_x^m$ to \eqref{eq:main} in distributions gives
\[
\begin{split}
 i\partial_t\partial_x^mu
 {}&+a\partial_x^{m+2}u
 +m a_x\partial_x^{m+1}u\\
 &+
 \sum_{j=2}^m\binom mj
 (\partial_x^ja)\partial_x^{m-j+2}u=0.
\end{split}
\]
All terms in this identity are well defined in $H^{-2}$.  Indeed, at
each fixed time $u,a\in H^m$, while
$\partial_x^{m+2}u\in H^{-2}$ and
$\partial_x^{m+1}u\in H^{-1}$; moreover,
$a\in W^{2,\infty}$ and $a_x\in W^{1,\infty}$.
Multiplication by a $W^{r,\infty}$ function is bounded on $H^{-r}$
for $r=1,2$, by duality from the corresponding multiplier bound on
$H^r$.  Consequently, $a\,\partial_x^{m+2}u\in H^{-2}$, whereas
$a_x\,\partial_x^{m+1}u\in H^{-1}$.
For $2\leq j\leq m$, both $\partial_x^ja$ and
$\partial_x^{m-j+2}u$ belong to $L^2$, since neither derivative order
exceeds $m$.  Hence
$(\partial_x^ja)\partial_x^{m-j+2}u\in L^1$ by Cauchy--Schwarz.
In one dimension $L^1(\T)\hookrightarrow H^{-1}(\T)$, by duality
from $H^1(\T)\hookrightarrow L^\infty(\T)$.  Finally,
$\partial_t\partial_x^mu=\partial_x^mu_t\in H^{-2}$ because
$u_t\in H^{m-2}$.  The identity may be justified by spatial
mollification: the first two products converge in $H^{-2}$ and
$H^{-1}$, respectively, while every product with $j\geq2$ converges
in $L^1$.
Multiplying this distributional identity by
$\varepsilon_\nu^{3/2}$ and pulling it back under the diffeomorphism
$(\tau,y)\mapsto(t,x)=(\varepsilon_\nu\tau,
\varepsilon_\nu y)$ gives the following chain-rule identities:
\[
\begin{gathered}
 \partial_\tau z_\nu
 =\varepsilon_\nu^{3/2}
  (\partial_t\partial_x^mu_\nu)(t_\nu,\varepsilon_\nu y),
 \qquad
 \partial_yz_\nu
 =\varepsilon_\nu^{3/2}
  (\partial_x^{m+1}u_\nu)(t_\nu,\varepsilon_\nu y),\\
 \partial_y^2z_\nu
 =\varepsilon_\nu^{5/2}
  (\partial_x^{m+2}u_\nu)(t_\nu,\varepsilon_\nu y),
 \qquad
 \partial_yA_\nu
 = (\partial_xa_\nu)(t_\nu,\varepsilon_\nu y).
\end{gathered}
\]
Using $a_\nu(t_\nu,\varepsilon_\nu y)
=\varepsilon_\nu A_\nu(\tau,y)$, these identities give
\eqref{eq:z-equation}, since the rescaled sum over $j\geq2$ is
$-R_\nu$.  For each fixed $\nu$,
$A_\nu\partial_y^2z_\nu\in H^{-2}(\T_\nu)$,
$(\partial_yA_\nu)\partial_yz_\nu\in H^{-1}(\T_\nu)$, and
$R_\nu\in L^1(\T_\nu)$.

All derivative orders in \eqref{eq:R} are at most $m$.  Hence
Cauchy--Schwarz in the original $x$ variable and the relation
$\dd y=\varepsilon_\nu^{-1}\dd x$ give
\[
\begin{split}
 \|R_\nu(\tau)\|_{L^1(I_\nu)}
 &\leq
 C\varepsilon_\nu^{1/2}
 \sum_{j=2}^m
 \|\partial_x^ja_\nu\|_{L^2(\T)}
 \|\partial_x^{m-j+2}u_\nu\|_{L^2(\T)}\\
 &\leq C_{\mathfrak a,M}\varepsilon_\nu^{1/2}.
\end{split}
\]
This proves \eqref{eq:R-bound} and completes the proof.
\end{proof}

\begin{proof}[Proof of Proposition~\ref{prop:no-bounded-family}]
Suppose the conclusion were false.  Then there would be a sequence
$(\varepsilon_\nu)_{\nu\geq1}\subset(0,1)$ with
$\varepsilon_\nu\rightarrow0$ and corresponding strong solutions
$u_\nu$ on
$[0,2\varepsilon_\nu]$, with initial data
$u_0^{\delta,\varepsilon_\nu}$, satisfying
\eqref{eq:contr-bound}.  The preceding definitions and
Lemmas~\ref{lem:coefficient-persistence}--\ref{lem:rescaled-equation}
give $A_\nu,z_\nu,R_\nu$ and all conclusions
\eqref{eq:A-convergence}--\eqref{eq:R-bound}.

Define the zero extension
\[
 \widetilde z_\nu(\tau,y)
 :=\boldsymbol 1_{I_\nu}(y)z_\nu(\tau,y),
 \qquad y\in\R.
\]
Since $z_\nu\in C([0,2];L^2(I_\nu))$ and zero extension is an
isometry, one has
\[
 \widetilde z_\nu\in C([0,2];L^2(\R)).
\]
By
\eqref{eq:z-L2}, after passing to a subsequence,
\begin{equation}
 \widetilde z_\nu\weakstarto z
 \quad\text{in }
 L^\infty([0,2];L^2(\R)).
\label{eq:weakstar}
\end{equation}
We next strengthen \eqref{eq:weakstar} to convergence in the weak
$L^2$ topology, uniformly in time.  Fix
$\varphi\in C_c^\infty(\R)$.  Here
$\langle f,\varphi\rangle:=\int_\R f(y)\varphi(y)\dd y$ denotes the $L^2$-scalar product.  For all large $\nu$, one has
$\supp\varphi\subset\subset I_\nu$, so $\varphi$ is an
admissible test function for \eqref{eq:z-equation} on the expanding
torus.  On the support of $\varphi$, the functions $z_\nu$ and
$\widetilde z_\nu$ coincide.  All the integrations by parts below are
performed only in the spatial variable $y$, inside $I_\nu$, and have
no boundary terms because $\varphi$ vanishes near the endpoints of
$I_\nu$.  Thus
\begin{equation}
\begin{split}
 \langle
 A_\nu z_{\nu,yy}
 +mA_{\nu,y}z_{\nu,y},\varphi
 \rangle
 =
 \langle \widetilde z_\nu,\,
 A_\nu\varphi_{yy}
 +(2-m)A_{\nu,y}\varphi_y
 +(1-m)A_{\nu,yy}\varphi
 \rangle.
\end{split}
\label{eq:weak-integration}
\end{equation}
Consequently the weak form of \eqref{eq:z-equation} is
\begin{equation}
\begin{aligned}
 i\frac{\dd}{\dd\tau}
   \langle\widetilde z_\nu(\tau),\varphi\rangle
 &+\left\langle\widetilde z_\nu,\,
 A_\nu\varphi_{yy}
 +(2-m)A_{\nu,y}\varphi_y
 +(1-m)A_{\nu,yy}\varphi\right\rangle\\
 &=\langle R_\nu,\varphi\rangle
 \qquad\text{in }\mathcal D'(0,2).
\end{aligned}
\label{eq:weak-time-identity}
\end{equation}
For $\varphi\in C_c^\infty(\R)$, set
\[
 f_{\nu,\varphi}(\tau)
 :=\langle\widetilde z_\nu(\tau),\varphi\rangle,
 \qquad
 B_\nu\varphi
 :=A_\nu\varphi_{yy}+(2-m)A_{\nu,y}\varphi_y
 +(1-m)A_{\nu,yy}\varphi.
\]
In this notation, \eqref{eq:weak-time-identity} becomes
$i f_{\nu,\varphi}'=-\langle\widetilde z_\nu,B_\nu\varphi\rangle
+\langle R_\nu,\varphi\rangle$ in $\mathcal D'(0,2)$.  Since the
support of $\varphi$ is fixed, \eqref{eq:A-convergence} implies that
there exists $\nu_\varphi$ such that
$\|B_\nu\varphi\|_{L^2}\leq C_\varphi$ for every
$\nu\geq\nu_\varphi$.  Combining this estimate with
\eqref{eq:z-L2} and \eqref{eq:R-bound}, we obtain, for every
$\nu\geq\nu_\varphi$,
\[
 \|f_{\nu,\varphi}\|_{L^\infty(0,2)}
 +\|f_{\nu,\varphi}'\|_{L^\infty(0,2)}
 \leq C_\varphi.
\]
Thus the family $\{f_{\nu,\varphi}:\nu\geq\nu_\varphi\}$ is uniformly
bounded and has a common Lipschitz constant.

To obtain a single subsequence valid for a dense family of test
functions, let
$\mathcal C=\{\varphi_1,\varphi_2,\ldots\}\subset C_c^\infty(\R)$
be dense in $L^2(\R)$ and closed under linear combinations with
coefficients in $\mathbb Q(i)$.  Set $S_0=\mathbb N$.  Inductively,
given an infinite $S_{j-1}\subset\mathbb N$, set
$T_j:=S_{j-1}\cap\{\nu\in\mathbb N:\nu\geq\nu_{\varphi_j}\}$.
The set $T_j$ is infinite; by Ascoli--Arzel\`a, choose an infinite
$S_j\subset T_j$
such that $f_{\nu,\varphi_j}$ converges uniformly on $[0,2]$ as
$\nu\to\infty$ with $\nu\in S_j$.  Choose $\nu_1\in S_1$ and then,
for every $j\geq2$, choose $\nu_j\in S_j$ with
$\nu_j>\nu_{j-1}$.
For each fixed $\ell$, if $j\geq\ell$, then
$\nu_j\in S_j\subset S_\ell$; hence
$f_{\nu_j,\varphi_\ell}$ converges uniformly on $[0,2]$.
After relabelling this diagonal subsequence, for every
$\varphi\in\mathcal C$ there is
$F_\varphi\in C([0,2])$ such that
\[
 \sup_{0\leq\tau\leq2}
 \left|
 \langle\widetilde z_\nu(\tau),\varphi\rangle
 -F_\varphi(\tau)
 \right|
 \longrightarrow0.
\]
For fixed $\tau$, the map $\varphi\mapsto F_\varphi(\tau)$ is
$\mathbb Q(i)$-linear on $\mathcal C$ and satisfies
\[
 |F_\varphi(\tau)|\leq M\|\varphi\|_{L^2},
 \qquad \varphi\in\mathcal C.
\]
Since $\mathbb Q(i)$ is dense in $\C$ and $\mathcal C$ is
dense in $L^2$, this map extends uniquely to a bounded complex-linear
functional on $L^2(\R)$.  By the Riesz representation theorem, there
is a unique
$z^\sharp(\tau)\in L^2(\R)$, with
$\|z^\sharp(\tau)\|_{L^2}\leq M$, such that
\[
 F_\varphi(\tau)=\langle z^\sharp(\tau),\varphi\rangle,
 \qquad \varphi\in\mathcal C.
\]
Let $\eta\in L^1(0,2)$ and $\varphi\in\mathcal C$.  Testing the
weak-star convergence \eqref{eq:weakstar} with
$\eta(\tau)\varphi(y)$ shows that
$\langle z^\sharp(\tau)-z(\tau),\varphi\rangle=0$ for almost every
$\tau$.  Countability of $\mathcal C$ gives one common null set for
all these identities, and density gives $z^\sharp=z$ outside it.  We
may therefore replace the
weak-star representative $z$ by $z^\sharp$ and continue to denote it
by $z$.

We now extend the convergence from $\mathcal C$ to arbitrary $L^2$
test functions.
For $\psi\in L^2(\R)$ and $\varphi\in\mathcal C$, the uniform bounds
for $\widetilde z_\nu$ and $z$ give
\[
\begin{split}
 \sup_{0\leq\tau\leq2}
 |\langle\widetilde z_\nu(\tau)-z(\tau),\psi\rangle|
 &\leq 2M\|\psi-\varphi\|_{L^2}\\
 &\quad+
 \sup_{0\leq\tau\leq2}
 |\langle\widetilde z_\nu(\tau)-z(\tau),\varphi\rangle|.
\end{split}
\]
Letting $\nu\to\infty$ and then approximating $\psi$ by an element of
$\mathcal C$ gives
\[
 \sup_{0\leq\tau\leq2}
 |\langle\widetilde z_\nu(\tau)-z(\tau),\psi\rangle|
 \longrightarrow0
 \qquad\text{for every }\psi\in L^2(\R).
\]
The same density estimate and the continuity of each $F_\varphi$ show
that $\tau\mapsto\langle z(\tau),\psi\rangle$ is continuous for every
$\psi\in L^2(\R)$.  Consequently,
\begin{equation}
 \widetilde z_\nu\longrightarrow z
 \quad\text{in }
 C([0,2];L^2(\R)_{\mathrm w}).
\label{eq:weak-continuity}
\end{equation}

At time zero, recalling the definition of $h$ in
\eqref{eq:h-choice} and writing $h^{(m)}:=\partial_y^m h$, we have
\begin{equation}
 \widetilde z_\nu(0,y)
 =
 \boldsymbol 1_{I_\nu}(y)\varepsilon_\nu^{1/2}
 u_\star^{(m)}(\varepsilon_\nu y)
 +\delta h^{(m)}(y)
\label{eq:z-initial}
\end{equation}
on $\R$ for all sufficiently large $\nu$, because the fixed compact
support of $h^{(m)}$ is then contained in $I_\nu$.  The first term is
uniformly bounded in $L^2(\R)$.  Moreover, for every
$\varphi\in C_c^\infty(\R)$,
\[
 \left|\int_\R
 \boldsymbol 1_{I_\nu}(y)\varepsilon_\nu^{1/2}
 u_\star^{(m)}(\varepsilon_\nu y)\varphi(y)\dd y\right|
 \leq
 \varepsilon_\nu^{1/2}\|u_\star^{(m)}\|_{L^\infty}
 \|\varphi\|_{L^1}
 \longrightarrow0.
\]
Density of $C_c^\infty(\R)$ in $L^2(\R)$ and the uniform $L^2$ bound
therefore show that this term converges weakly to zero.  It follows
that
\begin{equation}
 z(0)=\delta h^{(m)}.
\label{eq:z0-limit}
\end{equation}

Let $\Phi\in C_c^\infty((0,2)\times\R)$.  For all large $\nu$, its
spatial support lies in $I_\nu$, and \eqref{eq:A-convergence} gives
\[
 B_\nu\Phi\longrightarrow k(y\Phi_{yy}+(2-m)\Phi_y)
 \quad\text{in }L^1(0,2;L^2(\R)).
\]
Testing \eqref{eq:weak-integration} against $\Phi$ and using
\eqref{eq:weakstar} and \eqref{eq:R-bound}, we obtain
\begin{equation}
 i\partial_\tau z
 + k\bigl(y\partial_y^2z+m\partial_yz\bigr)=0
\quad\text{on }(0,2)\times\R.
\label{eq:limit-model}
\end{equation}
By \eqref{eq:h-choice},
$\widehat{\delta h^{(m)}}(-1/k)
=\delta(-i/k)^m\widehat h(-1/k)\neq0$.
Lemma~\ref{lem:fourier}, applied on
$[0,1]$, contradicts
$z\in C_{\mathrm w}([0,2];L^2(\R))$. 
\end{proof}
\begin{proof}[Proof of Theorem~\ref{thm:main}]
Choose $\delta_n\downarrow0$.  Proposition~\ref{prop:no-bounded-family},
with $\delta=\delta_n$ and $M=n$, allows us to choose
$\varepsilon_n>0$ so small that
$2\varepsilon_n<1/n$ and, inductively,
$\varepsilon_n<\varepsilon_{n-1}/2$ for $n\geq2$, such that no strong
solution with datum $u_{0,n}:=u_0^{\delta_n,\varepsilon_n}$
can remain bounded by $n$ in $H^m$ on
$[0,2\varepsilon_n]$.  Set $t_n=2\varepsilon_n$.
Then $t_n\rightarrow0$, and \eqref{eq:uniform-data-distance} gives
$\|u_{0,n}-u_\star\|_{H^m}\leq C_h\delta_n\to0$, proving the theorem.
\end{proof}

\bibliographystyle{amsplain}
\bibliography{references}

\end{document}